\documentclass[a4paper,12pt]{amsart}

\usepackage{a4wide}
\usepackage{pgf,tikz}
\usepackage{amssymb}
\usepackage{enumerate}
	
\usepackage{amsmath}

\newif\ifdetails
\detailstrue
\newcommand{\DETAIL}[1]%
{\ifdetails\par\fbox{\begin{minipage}{0.9\linewidth}\textit{Detail:}
      #1\end{minipage}}\par\fi}
\newcommand{\TODO}[1]%
{\ifdetails\par\fbox{\begin{minipage}{0.9\linewidth}\textbf{TODO:}
      #1\end{minipage}}\par\fi}

\usepackage{makecell}
\usepackage{relsize}
\usepackage{booktabs}

\usepackage[pagewise,displaymath, mathlines]{lineno}
\newtheorem{lemma}{Lemma}
\newtheorem{proposition}[lemma]{Proposition}
\newtheorem{theorem}[lemma]{Theorem}
\newtheorem{corollary}[lemma]{Corollary}
\theoremstyle{remark}

\newtheorem{remark}{Remark}

\newtheorem{definition}[lemma]{Definition}

\DeclareMathOperator{\N}{N}
\DeclareMathOperator{\diam}{diam}

\DeclareMathOperator{\ecc}{ecc}
\newcommand{\U}{\mathcal{U}}
\newcommand{\binomt}[2]{\tbinom{#1}{#2}}
\usepackage{caption}
\usepackage{subcaption}
\usepackage{float} % provides H as float placement specifier
\usepackage[pdftex,a4paper,citecolor = blue, colorlinks=true,urlcolor=blue]{hyperref}
\usepackage{mathrsfs}
\usetikzlibrary{arrows}

\newcommand{\old}[1]{{}}
\title[Diameter vs. Max. connected sets in unicyclic graphs]{Unicyclic graphs with given diameter and the maximum number of connected sets}

\author{Audace A. V. Dossou-Olory}

\address{Audace A. V. Dossou-Olory \\ Institut National de l'Eau \\ and  Institut de Math\'ematiques et de Sciences Physiques, Dangbo \\ Universit\'e d'Abomey-Calavi, B\'enin \\ \textbf{ORCID} \url{0000-0003-2065-117X}}
\email{audace@aims.ac.za \quad or \quad audace.dossouolory@uac.bj}

\author{Ahmed Alghafri}
\address{Ahmed Alghafri \\ Independent researcher}
\email{ahmeddevfy@gmail.com}

\author{A. Ganiou D. Atindehou}
\address{A. Ganiou D. Atindehou \\ D\'epartement de Math\'ematiques, FAST, Universit\'e d'Abomey-Calavi, B\'enin}
\email{ganiou.atindehou@fast.uac.bj}


\begin{document}

\begin{abstract}		
A set of vertices in a graph is said to be connected if it induces a connected graph. The interplay between the order $n$ and the diameter $d$ of a graph imposes structural constraints that can vary substantially depending on their relative magnitudes. In particular, the nature of an extremal graph may be significantly different when the diameter is small compared with the order, and when the diameter is large, making a complete characterization particularly challenging. In this paper, we characterise the structure of unicyclic graphs that attain the maximum number of connected sets, as a function of both diameter and order. We first show that every maximiser consists of a diametral path, the cycle, and pendant edges all attached to one vertex of eccentricity at most $d-1$. We then prove that for every $d\ge 3$ and every sufficiently large order $n$ the unique maximiser is a graph with a $4$-cycle when $d\le 12$, and a graph with a $6$-cycle when $d\ge 13$. For $3\le d\le 24$ we determine the maximisers for every order.

\end{abstract}

\maketitle

\section{Introduction}\label{Intro:main}

All graphs considered in this paper are of finite order (i.e. the number of vertices) and simple. A connected set in a graph $G=(V(G), E(G))$ is a set $S\subseteq V(G)$ that induces a connected subgraph in $G$. For $u,v \in V(G)$, we denote by $\N(G),~\N(G)_v,~\N(G)_{u,v}$ the number of connected sets in $G$, those that involve $v$, and those that involve both $u$ and $v$, respectively. On the other hand, $G-v$ (resp. $G-uv$) denotes the graph that remains upon deleting vertex $v$ (resp. edge $uv$) in $G$; we simply write $G-u-v$ instead of $(G-u)-v$. More generally, $G-S$ represents the graph obtained from $G$ by deleting all elements of $S$. A $u-v$ path in $G$ is a path between vertices $u$ and $v$, i.e. $(u=)w_0 w_1 \cdots w_{m-1} w_m(=v)$ such that $w_i w_{i+1} \in E(G)$ for all $0\leq i \leq m-1$. As usual, the $n$-vertex path will be denoted by $P_n$. If $v \in V(G)$ is a leaf (i.e. a vertex of degree $1$), then a \emph{pendant edge} at $v$ is the unique edge incident with $v$ in $G$. By $C_n= v_0v_1v_2\cdots v_{n-1}$ we mean the cycle whose vertices are $v_0,v_1,v_2,\ldots, v_{n-1}$ in this order, i.e. $v_{n-1}$ is adjacent to $v_0$, and $v_jv_{j+1}$ is an edge for all $0\leq j \leq n-2$.  The girth of $G$ is the minimum order among the cycles (if any) in $G$. 

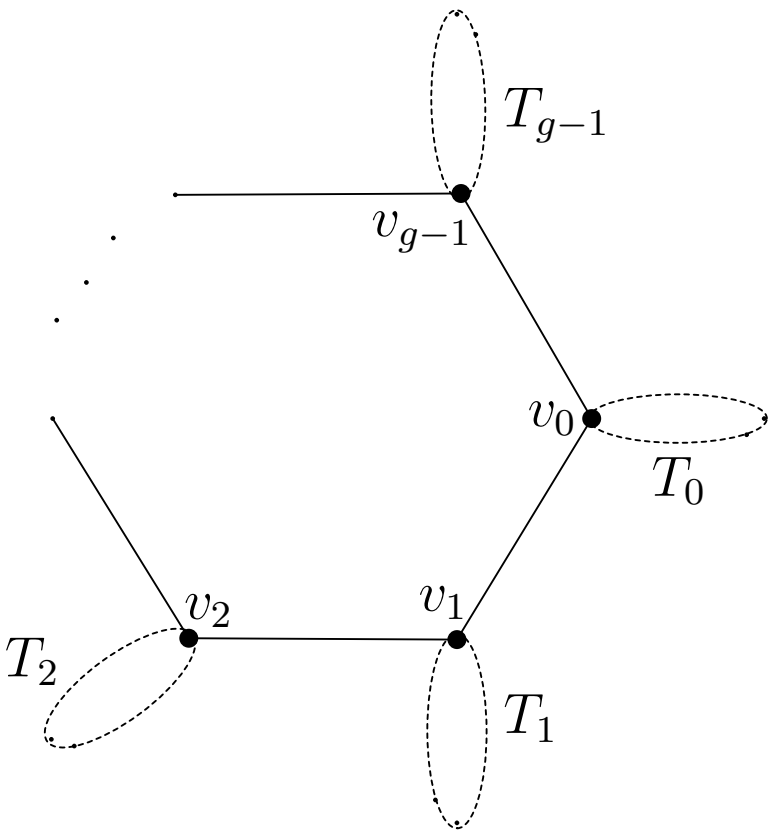
\begin{figure}[H]\centering
	\resizebox{0.32\textwidth}{!}{%
	\begin{tikzpicture}[line cap=round,line join=round,>=triangle 45,x=1.0cm,y=1.0cm]
	\draw (8.38,8.27) node[anchor=north west] {$v_0$};
	\draw (7.57,6.9) node[anchor=north west] {$v_1$};
	\draw (5.83,6.84) node[anchor=north west] {$v_2$};
	\draw (7.22,9.68) node[anchor=north west] {$v_{g-1}$};
	\draw (9.3,7.86) node[anchor=north west] {$T_0$};
	\draw (8.2,6.1) node[anchor=north west] {$T_1$};
	\draw (4.5,6.52) node[anchor=north west] {$T_2$};
	\draw (8.2,10.6) node[anchor=north west] {$T_{g-1}$};
	\draw (9,8)-- (8,6.36);
	\draw (6.01,6.37)-- (8,6.36);
	\draw (6.01,6.37)-- (5,8);
	\draw (9,8)-- (8.03,9.67);
	\draw (8.03,9.67)-- (5.91,9.66);
	\draw [rotate around={-88.78:(8.01,10.33)},dash pattern=on 1pt off 1pt] (8.01,10.33) ellipse (0.7cm and 0.2cm);
	\draw [rotate around={0.07:(9.64,8)},dash pattern=on 1pt off 1pt] (9.64,8) ellipse (0.66cm and 0.18cm);
	\draw [rotate around={-89.87:(8,5.68)},dash pattern=on 1pt off 1pt] (8,5.68) ellipse (0.72cm and 0.22cm);
	\draw [rotate around={36.22:(5.5,6)},dash pattern=on 1pt off 1pt] (5.5,6) ellipse (0.67cm and 0.24cm);
	
	\fill [color=black] (9,8) circle (2.0pt);
	\fill [color=black] (8,6.36) circle (2.0pt);
	\fill [color=black] (6.01,6.37) circle (2.0pt);
	\fill [color=black] (5,8) circle (0.5pt);
	\fill [color=black] (8.03,9.67) circle (2.0pt);
	\fill [color=black] (5.91,9.66) circle (0.5pt);
	\fill [color=black] (5.25,9.01) circle (0.5pt);
	\fill [color=black] (5.45,9.34) circle (0.5pt);
	\fill [color=black] (5.03,8.73) circle (0.5pt);
	\fill [color=black] (8,11) circle (0.5pt);
	\fill [color=black] (10.28,8) circle (0.5pt);
	\fill [color=black] (8,5) circle (0.5pt);
	\fill [color=black] (4.99,5.62) circle (0.5pt);
	\fill [color=black] (8.14,10.85) circle (0.5pt);
	\fill [color=black] (10.15,7.88) circle (0.5pt);
	\fill [color=black] (7.84,5.17) circle (0.5pt);
	\fill [color=black] (5.16,5.57) circle (0.5pt);
	\end{tikzpicture}}
	\caption{The shape of unicyclic graphs with girth $g$: here $T_0, T_1,\ldots,T_{g-1}$ are trees rooted at $v_0,v_1,\ldots,v_{g-1}$, respectively.}\label{ShapeUnic}
\end{figure}

A connected graph in which there is only cycle's subgraph is called a unicyclic graph. Thus, every unicyclic graph $G$ whose girth is $g$ can be constructed by starting with the cycle $C_g=v_0v_1 \cdots v_{g-1}$ and some (pairwise vertex disjoint) rooted trees $T_0,T_1,\ldots,T_{g-1}$, and then identifying the root of $T_j$ with $v_j$, for all $0\leq j \leq g-1$; see Figure~\ref{ShapeUnic} for a picture. 

%%%%%%%%%%%%%%%%%%%%
{%
Unicyclic graphs constitute an important class of
tree-like structures in extremal graph theory. Their structure makes a natural intermediate class between
trees and more general connected graphs. On the other hand, the diameter is particularly relevant when studying unicyclic graphs because it constrains
the possible positions of the unique cycle and
the trees attached to it. Several authors have investigated unicyclic
graphs with prescribed order and diameter,
primarily in connection with degree-based and
distance-based topological indices. For instance, Alfuraidan, Balachandran and
Vetr\'ik~\cite{Alfuraidan2021} investigated the
general multiplicative Zagreb indices of
unicyclic graphs with prescribed order and
diameter. A related contribution is due to Alfuraidan,
Das, Vetr\'ik and Balachandran~\cite{Alfuraidan2022},
who studied the general Randi\'c index of
unicyclic graphs with given order and diameter.
They characterised the unique graph attaining
the minimum general Randi\'c index for the
parameter range considered in their work. Other investigations include the extremal
Mostar index of unicyclic graphs with prescribed
order and diameter, as well as extremal
Sombor-type indices. More recently, Raza, Akhter, Mondal and
Ghorbani~\cite{Raza2025} studied the Euler
Sombor index and characterised the unicyclic
graph attaining its maximum among graphs of
prescribed order and diameter. These contributions establish a body of literature on diameter-constrained
unicyclic graphs. However, the extremal
parameter in these investigations is generally
a degree-based or distance-based graph
invariant, rather than the number of connected sets.

\medskip
The enumeration of connected subgraphs is a
classical topic in graph theory, with connections
to network analysis~\cite{Maxwell2014,milo2002network}. An early important contribution to the study
of connected sets in trees is due to
Jamison~\cite{Jamison1983}, who investigated
the average number of vertices in a subtree
of a tree. Subsequently, Sz\'ekely and
Wang~\cite{szekely2005subtrees} established
extremal results for the number of subtrees
of a tree. In particular, they showed that
among all trees of order $n$, the path has
the minimum number of subtrees, whereas
the star has the maximum number. The algorithmic aspects of this problem have
also received attention. Yan and Yeh
\cite{YanYeh2006} developed a linear-time
algorithm for enumerating subtrees of trees.
Tittmann, Averbouch and Makowsky
\cite{Tittmann2011} investigated the
enumeration of vertex-induced subgraphs
according to their number of connected
components. From an extremal perspective, the problem
becomes particularly interesting when one
restricts attention to connected graphs or
specific graph classes. In this direction,
Dossou-Olory (the first author of this paper)~\cite{Audacegenral2018}
established general results on the minimum
and maximum number of connected sets among connected graphs and
unicyclic graphs of a given order. A further development is provided by Luo
and Xu~\cite{LuoXu2023}, who investigated
extremal problems for connected set
enumeration. They established upper and
lower bounds in terms of several graph
parameters, including order, chromatic
number, independence number, matching
number and connectivity. Their work confirms the increasing interest
in the enumeration of connected sets
as an independent extremal graph invariant.

\medskip
One of the first systematic investigations
of the number of connected sets
in unicyclic graphs  is due to Dossou-Olory
\cite{Audacegenral2018}. Let $G_{3,n-3}$ denote the graph obtained
by identifying a vertex of a triangle with
an end vertex of a path of order $n-2$.
Also, let $Q_n$ denote the graph obtained
from the star $S_n$ by adding an edge
between two of its pendant vertices. The main results~\cite{Audacegenral2018} establish that, among all
unicyclic graphs of order $n\geq 3$, $\N(G)\geq
\frac{n^2+3n-4}{2}$
with equality if and only if $
G=G_{3,n-3}$. Furthermore, for $n>5$, $
\N(G)\leq n+2^{n-1}$
with equality if and only if $
G= Q_n$. A subsequent contribution by Dossou-Olory
\cite{AudaceGirth2018} extended this investigation. In that paper, the author considered the
family
consisting of connected graphs of order $n$,
with $c$ cycles, girth $g$ and $k$ pendant
vertices. The paper provides a partial characterisation
of the graphs in this family that maximise
the number of connected sets. More importantly, for the special case
$c=1$, corresponding precisely to unicyclic
graphs, it gives a complete characterisation
of the maximisers. Explicit expressions for the maximum number
of connected sets are also
obtained under the following combinations
of constraints: prescribed order, girth and number
  of pendant vertices; prescribed order and girth; prescribed order alone.

Another important direction concerns the
influence of pendant vertices and cut vertices
on the number of connected sets. A vertex $v$ of a connected graph $G$ is
a cut vertex if its removal increases the
number of connected components. Pendant
vertices, on the other hand, are vertices
of degree one. In~\cite{AudaceCut2019} Dossou-Olory
investigated the maximum number of connected
sets in connected graphs of
prescribed order and number of cut vertices. The author characterised the extremal graphs
and also established results for graphs with
prescribed order and number of pendant
vertices. An important observation is that the cycle
has the smallest number of connected induced
subgraphs among all connected graphs without
cut vertices. More recently, Dossou-Olory
\cite{DossouOlory2026} extended this line
of investigation. He considers unicyclic graphs of
prescribed order $n$ and number $c$ of cut
vertices. A complete description of the
extremal unicyclic graphs is obtained for
all admissible pairs $(n,c)$. An interesting finding is that the maximal
unicyclic graphs generally belong to two
possible structural configurations, although
uniqueness occurs for infinitely many
parameter values. Moreover, the extremal
cycle has length at most four. These investigations demonstrate that pendant
vertices, cut vertices and girth are fundamental
structural parameters in extremal problems
involving connected sets. However, the
diameter introduces an additional geometric
constraint that has not been incorporated
into the aforementioned characterisations. 

\medskip
Determining the structure of a graph that maximises the number of connected sets among all graphs of a prescribed order and diameter is a highly non-trivial extremal problem. Indeed, the nature of an extremal graph may be significantly different when the diameter is small compared with the order, allowing for highly concentrated and densely interconnected structures, and when the diameter is large, which forces the graph to accommodate longer paths and imposes stronger restrictions on how its vertices can be interconnected. Consequently, one should not expect a single structural pattern to remain extremal throughout the entire range of admissible values of the order $n$ and the diameter $d$, making a complete characterization particularly challenging. Furthermore, the extremal graph is not necessarily unique for every admissible pair $(n,d)$. Such a phenomenon is not unusual in extremal graph theory, where the structure of extremal configurations often depends intricately on the prescribed parameters and on the particular graph invariant under consideration.

The problem of maximising
the number of connected sets
in unicyclic graphs when both the order and
the diameter are prescribed constitutes a new problem, which is our main subject of investigation in this paper.

\medskip
The following is known:

\begin{theorem}[\cite{Audacegenral2018}]\label{diam=2}
Among all unicyclic graphs of order $n \geq 6$, the graph obtained by attaching $n-3$ pendant edges to the same vertex of $C_3$, uniquely maximises the number of connected sets.
\end{theorem}

\medskip
For two vertices $u$ and $v$ in a connected graph $G$, the minimum length of a $u-v$ path in $G$ defines the distance between $u$ and $v$; the \textit{diameter} of $G$ is the maximum distance between any two vertices. We denote by $\mathcal{U}(n,d)$ the set of all unicyclic graphs on $n$ vertices and with diameter $d$. Thus $n\geq d+2$ holds for this family.  By a \emph{maximiser}, we mean a graph $G\in \mathcal{U}(n,d)$ that achieves the maximum number of connected sets, given $n$ and $d$. 

Clearly, $\mathcal{U}(n,1)=\{C_3\}$ if $n=3$ and $\mathcal{U}(n,1)=\emptyset$ if $n \neq 3$. On the other hand, the graph described in Theorem~\ref{diam=2} is of diameter $2$, and therefore remains the unique maximiser in $\mathcal{U}(n,2)$. Thus we assume $d\geq 3$ and $n\geq d+2$ in our search for graphs in $\mathcal{U}(n,d)$ with the maximum number of connected sets.

\medskip
Our main results are the following. Theorem~\ref{thm:structure} shows that every maximiser in $\U(n,d)$
consists of a diametral path $P$, the cycle $C$ (which meets $P$ in a subpath), and $n-|V(P\cup C)|$ pendant
edges all attached to one vertex of $P\cup C$ whose eccentricity in $P\cup C$ is at most $d-1$. Theorem~\ref{thm:main}
shows that for every $d\ge 3$ and every large $n$ the unique maximiser is the graph $Q_{n,d}$ (a $4$-cycle in
the middle of a diametral path, with all pendant edges at one of its vertices) when $3\le d\le 12$, and the
graph $S_{n,d}$ (the same with a $6$-cycle) when $d\ge 13$; see Figure~\ref{fig:QS}. For $3\le d\le 24$,
Theorem~\ref{thm:small} gives the maximisers for every $n\ge d+2$.

The paper is organised as follows. Section~\ref{sec:TWOpaper} collects known facts on connected sets of paths and cycles, and
Section~\ref{Sec:THREEpaper} settles the case $n=d+2$. In Section~\ref{sec:structure} we prove the structure theorem. In
Section~\ref{sec:core} we count the connected sets of the graphs $P\cup C$ (the \emph{cores}) and those through
each of their vertices, in closed form. Section~\ref{sec:large} proves the main theorem, Section~\ref{sec:small}
gives the complete answer for $3\le d\le 24$, and Section~\ref{case:diam3} treats diameter $3$. The
computations in Sections~\ref{sec:large} and~\ref{sec:small} are done by a Python script,
\texttt{verify\_diameter.py}, which we provide with the paper; it also checks the structure theorem against all
unicyclic graphs with at most $13$ vertices.

\section{Preliminary results} \label{sec:TWOpaper}

The distance between two vertices $u_1,u_2$ in a connected graph $G$ is denoted by $d_G(u_1,u_2)$, and the diameter of $G$ by $\diam(G)$. By a diametral path in $G$, we mean a shortest path of length $\diam(G)$. 

\medskip
We first mention some known results that are relevant to us.

\begin{lemma}[\cite{szekely2005subtrees}]\label{PnPnu}
Let $n$ be a nonnegative integer. We have $\N(P_n)=\binom{n+1}{2}$, and $\N(P_n)_u=n$ if $u$ is a leaf (pendant vertex) of $P_n$.
\end{lemma}

\begin{lemma}[\cite{AudaceGirth2018,AudaceCut2019}]\label{cyclev}
Let $n$ be a nonnegative integer. We have $\N(C_n)_v=1+\binom{n}{2}$, and $\N(C_n)=n^2-n+1=1+2\binom{n}{2}$ for any $v\in V(C_n)$.
\end{lemma}

\medskip
We give another basic lemma, yet useful for our treatments.

\begin{lemma}\label{lem:basicCycle}
For the cycle $C_n=u_0u_1 \cdots u_{n-1}$, we have
\begin{align*}
&\N(C_n-u_j)_{u_0}=  j(n-j) = \N(C_n-u_0)_{u_j}\,,\\
&\N(C_n)_{u_0,u_j}=1+\binom{n}{2} - j(n-j)\,,\\
&\N(C_n-u_0-u_j)=\binom{j}{2}+\binom{n-j}{2}\,,
\end{align*}
for all $0\leq j \leq n-1$. 
\end{lemma}

\begin{proof}
Fix $1\leq j \leq n-1$ (the case where $j=0$ comes directly from Lemmas~\ref{PnPnu} and~\ref{cyclev}. Since $C_n-u_0$ and $C_n-u_j$ are both $P_{n-1}$, we have
\begin{align*}
\N(C_n-u_j)_{u_0}=  \N(P_{j})_w \cdot \N(P_{n-j})_w  = \N(C_n-u_0)_{u_j}\,,
\end{align*}
where $w$ is a leaf in each of these paths. Thus
\begin{align*}
\N(C_n-u_j)_{u_0}= \N(C_n-u_0)_{u_j}=j(n-j)
\end{align*}
and
\begin{align*}
\N(C_n)_{u_0,u_j}=\N(C_n)_{u_0} - \N(C_n-u_j)_{u_0}=1+\binom{n}{2} - j(n-j)\,.
\end{align*}
In particular, 
\begin{align*}
\N(C_n)_{u,v}=1+\binom{n}{2} - (n-1)=1+\binom{n-1}{2}=\frac{n^2-3n+4}{2}
\end{align*}
for any two adjacent vertices $u$ and $v$ in $C_n$. On the other hand, the connected components of $C_n-u_0-u_j$ are (possibly empty) paths $P_{j-1}$ and $P_{n-j-1}$, giving us 
\begin{align*}
\N(C_n-u_0-u_j)=\N(P_{j-1}) + \N(P_{n-j-1})=\binom{j}{2}+\binom{n-j}{2}\,.
\end{align*}
This completes the proof.
\end{proof}

\medskip
We postpone the search for maximisers in the case $d=3$ to Section~\ref{case:diam3}. In all that follows, we assume $d\geq 4$ and $n\geq d+2$. Note that $\diam(C_n)=\lfloor \frac{n}{2} \rfloor$. We will show, not surprisingly, that cycles are not good candidates for maximisers.

\begin{lemma}\label{G'-Cn}
For every integer $n > 5$, there exists $G' \in  \mathcal{U}(n,\lfloor \frac{n}{2} \rfloor)$ such that $\N(G') > \N(C_n)$.
\end{lemma}

\begin{proof}
We distinguish two cases based on the parity of $n$.
\begin{itemize}
\item For $n$ even, let $G'$ be the graph obtained from $C_{n-1}=v_0 v_1 \cdots v_{n-2}$ by adding a new vertex $v_{n-1}$ adjacent to $v_0$. We have 
$$\diam(G') = 1+ \diam(C_{n-1})=1+\Big \lfloor \frac{n-1}{2} \Big \rfloor = \Big \lfloor \frac{n}{2} \Big \rfloor$$ and
\begin{align*}
\N(G')&=\N(G')_{v_{n-1}}+\N(G'-v_{n-1})=(1+\N(G')_{v_{n-1},v_0})+\N(C_{n-1})\\
&=1+\N(C_{n-1})_{v_0}+\N(C_{n-1})=1+1+\binom{n-1}{2}+1+2\binom{n-1}{2}\\
&=3+3\binom{n-1}{2}=3\cdot \frac{n^2-3n+4}{2}\,.
\end{align*}
Thus
\begin{align*}
\N(G') - \N(C_n) =3\cdot \frac{n^2-3n+4}{2} - (n^2-n+1)=\frac{(n-5)(n-2)}{2} >0\,.
\end{align*}
\item For $n$ odd, let $G'$ be the graph obtained from $C_{n-2}=v_0 v_1 \ldots v_{n-3}$ by adding two new vertices $v_{n-2},~v_{n-1}$ adjacent to $v_0$ and $v_{n-3}$, respectively. The distance between $v_{n-2}$ and $v_{n-1}$ is $3$ in $G'$. We have 
$$\diam(G') = \max \{3, 1+ \diam(C_{n-2})\}= \max \Big \{3, 1+\Big \lfloor \frac{n-2}{2} \Big \rfloor \Big \} = \Big \lfloor \frac{n}{2} \Big \rfloor\,.$$
The graphs $G'- v_{n-1}$ and $G'- v_{n-2}$ are isomorphic, while both admit the same shape as that described in the case where $n$ is even. Thus
\begin{align*}
\N(G')&=\N(G'-v_{n-1})+\N(G'-v_{n-2})_{v_{n-1}} + \N(G')_{v_{n-1},v_{n-2}}\\
&=\Big( 3+3\binom{n-2}{2} \Big) + \Big( 2+\binom{n-2}{2} \Big) +\N(G')_{v_{n-1},v_{n-2}}\,.
\end{align*}
A connected set in $G'$ that contains both $v_{n-1},v_{n-2}$ must also contain both $v_0, v_{n-3}$, i.e. $\N(G')_{v_{n-1},v_{n-2}}= \N(C_{n-2})_{v_0,v_{n-3}}$. Thus
\begin{align*}
\N(G')&=5+4\binom{n-2}{2} + \N(C_{n-2})_{v_0,v_{n-3}}=5+4\binom{n-2}{2} +  1+\binom{n-3}{2}\\
&=4n-6+ 5\binom{n-3}{2}\,.
\end{align*}
Therefore,
\begin{align*}
\N(G') - \N(C_n) &=4n-6+ 5\binom{n-3}{2} - 1 - 2\binom{n}{2}=5-2n+ 3\binom{n-3}{2}\\
&=n-7+3\binom{n-4}{2} >0\,.
\end{align*}
\end{itemize}
This completes the proof of the lemma.
\end{proof}

\medskip
Hence, in the search for maximisers, we can always exclude cycles. The special case $n=d+2$ is covered in the next section.

\section{The family $\mathcal{U}(d+2,d)$ with $d>3$} \label{Sec:THREEpaper}

We begin with a lemma. 

\begin{lemma}\label{lem:nd2Concave}
For integers $0\leq i \leq d-2$ and $1\leq j \leq 2$, let $L_{i,j}$ be the graph obtained from the path $v_0 v_1 \cdots v_i v_{i+1} \cdots v_{i+j} \cdots v_d$ by adding a new vertex $w$ adjacent to both $v_i$ and $v_{i+j}$. It holds that
\begin{align*}
f_j(i):=\N(L_{i,j})_w = -j i^2 +j(d-j)i +j+1+ 2j(d+1-j)\,.
\end{align*}
In particular, the function $x \mapsto f_j(x)$ is concave in $[0,d-2]$.
\end{lemma}

\begin{proof}
We decompose $\N(L_{i,j})_w$ as
\begin{align*}
\N(L_{i,j})_w=\N(L_{i,j})_{w,v_i,v_{i+j}} + \N(L_{i,j}-v_{i+j})_{w,v_i} +\N(L_{i,j}-v_i)_w\,.
\end{align*}
Since $1\leq j \leq 2$, the subpath $v_i v_{i+1} \cdots v_{i+j}$ contains precisely two or three vertices. Thus
\begin{align*}
\N(L_{i,j})_{w,v_i,v_{i+j}}=j \N(P_{i+1})_y \N(P_{d+1-i-j})_y\,,
\end{align*}
where $y$ is a leaf in each of these paths. The graph $L_{i,j}-v_{i+j}$ has $P_{d-i-j}$ (possibly empty path) as a connected component, while  $L_{i,j}-v_i$ has $P_i$ (possibly empty path) as a connected component. Thus
\begin{align*}
\N(L_{i,j}-v_{i+j})_{w,v_i}=j \N(P_{i+1})_y\,, \quad \N(L_{i,j}-v_i)_w=1+ j \N(P_{d+1-i-j})_y\,,
\end{align*}
where $y$ is a leaf in each of these paths. It follows that
\begin{align*}
f_j(i):=\N(L_{i,j})_w&=j(i+1)(d+1-i-j) + j(i+1) + 1+j(d+1-i-j)\\
&= -j i^2 +j(d-j)i +j+1+ 2j(d+1-j)\,.
\end{align*}
It is now obvious that $x \mapsto f_j(x)$ is concave in $[0,d-2]$, which completes the proof.
\end{proof}

\medskip
For a suitable choice of $m$, the graph $L_{m,2}$ (as defined in Lemma~\ref{lem:nd2Concave}) realises the maximum number of connected sets over the family $\mathcal{U}(d+2,d)$. 

\begin{theorem}\label{thm:n=d+2}
Among all unicyclic graphs on $n=d+2$ vertices and with diameter $d>3$, the graph $L_{m,2}$ (see Lemma~\ref{lem:nd2Concave}), where  $m=(d-2)/2$ if $d$ is even, and $m=(d-3)/2$ if $d$ is odd, uniquely maximises the number of connected sets.
\end{theorem}

\begin{proof}
Let $G\in \mathcal{U}(n=d+2,d>3)$. Fix a diametral path $P=v_0v_1 \cdots v_d$ in $G$. Then there is only one vertex, say $w$ of $G$ that does not lie on $P$. This vertex $w$ necessarily belongs to $G$'s cycle. Moreover, $w$ is adjacent to exactly two vertices, say $v_i$ and $v_{i+j}$ of $G$, for some $i,~ j$. Consequently, $1\leq j \leq 2$ by $P$ being a shortest $v_0-v_d$ path. So we can assume, without loss of generality, that $0\leq i \leq d/2\leq d-2$. Thus $G$'s cycle contains between $3$ and $4$ vertices. In particular, $G$ corresponds to the graph $L_{i,j}$ described in Lemma~\ref{lem:nd2Concave}. By the definition of vertex $w$ from Lemma~\ref{lem:nd2Concave}, the graph $L_{i,j}-w$ is the path $P_{d+1}$. This implies that
\begin{align*}
\N(L_{i,2}) - \N(L_{i,1}) &= \N(L_{i,2})_w - \N(L_{i,1})_w\\
& = \big(-2i^2+2(d-2)i +3 + 4(d-1) \big) - \big(-i^2+(d-1)i +2 +2d \big)\\
&=-i^2 + (d-3) i +2d-3 > 0\,,
\end{align*}
where the inequality follows from $i\leq d-2$. This shows that $G$'s cycle must contain exactly $4$ vertices (i.e. $j=2$) if $G$ is to be a maximiser. Hence, the maximiser on $n=d+2$ vertices and with diameter $d$ is $L_{i^*,2}$, where $0\leq i^* \leq d/2$ is a value at which $f_2(i)=\N(L_{i,2})_w$ attains its maximum. It is easy to see that
\begin{align*}
\N(L_{i,2})_w = -2i^2+2(d-2)i +3 + 4(d-1) 
\end{align*}
is maximised at $(d-2)/2$. Hence, $i^*=(d-2)/2$ if $d$ is even, and $i^*\in \big\{\frac{d-3}{2}, \frac{d-1}{2} \big\}$ if $d$ is odd (both values of $i^*$ yield the same graph in this case). The proof of the theorem is now complete.

\end{proof}

\medskip
In the next section, we consider the case corresponding to $n>d+2$ and $d>3$.

\section{The structure of the maximisers}\label{sec:structure}

We first state a known result, an equivalent statement of which can be found in~\cite{AudaceGirth2018} and \cite{DossouOlory2026}.

\begin{lemma}[\cite{AudaceGirth2018,DossouOlory2026}]\label{singleBranch}
	Let $L,M,R$ be three connected and pairwise vertex disjoint graphs, and $l \in V(L),~ r\in V(R), ~u,v \in V(M)$ be fixed. Denote by $G$ the graph obtained from $L,M,R$ by identifying $l$ with $u$, and $r$ with $v$. Similarly, let $G'$ (resp. $G''$) be the graph obtained from $L,M,R$ by identifying both $l,r$ with $u$ (resp. both $l,r$ with $v$); see Figure~\ref{diagGGpGpp} for a diagram.
	\begin{figure}[htbp]\centering
		\definecolor{qqqqff}{rgb}{0.,0.,1.}
		\resizebox{0.75\textwidth}{!}{%
		\begin{tikzpicture}[line cap=round,line join=round,>=triangle 45,x=1.0cm,y=1.0cm]
		rectangle (17.25469285535401,15.543118314192673);
		\draw [dash pattern=on 2pt off 2pt] (8.02,12.78)-- (10.02,12.78);
		\draw [dash pattern=on 2pt off 2pt] (10.02,12.78)-- (10.,12.);
		\draw [dash pattern=on 2pt off 2pt] (10.,12.)-- (10.02,11.26);
		\draw [dash pattern=on 2pt off 2pt] (10.02,11.26)-- (8.,11.26);
		\draw [dash pattern=on 2pt off 2pt] (8.,11.26)-- (8.,12.);
		\draw [dash pattern=on 2pt off 2pt] (8.,12.)-- (8.02,12.78);
		\draw [dash pattern=on 2pt off 2pt] (6.48,12.56)-- (8.,12.);
		\draw [dash pattern=on 2pt off 2pt] (6.48,11.48)-- (8.,12.);
		\draw [dash pattern=on 2pt off 2pt] (6.48,12.56)-- (6.48,11.48);
		\draw [dash pattern=on 2pt off 2pt] (10.,12.)-- (11.48,12.48);
		\draw [dash pattern=on 4pt off 4pt] (10.,12.)-- (11.46,11.46);
		\draw [dash pattern=on 2pt off 2pt] (11.48,12.48)-- (11.46,11.46);
		\draw (8.002875389073733,12.308886980787792) node[anchor=north west] {$l,u$};
		\draw (9.126357554291436,12.19457622267538) node[anchor=north west] {$v,r$};
		\draw (6.736460949518799,12.287683803799489) node[anchor=north west] {$L$};
		\draw (10.70036563986977,12.304751529462257) node[anchor=north west] {$R$};
		\draw [dash pattern=on 2pt off 2pt] (4.,10.)-- (6.,10.);
		\draw [dash pattern=on 2pt off 2pt] (6.,10.)-- (5.98,9.22);
		\draw [dash pattern=on 2pt off 2pt] (5.98,9.22)-- (6.,8.48);
		\draw [dash pattern=on 2pt off 2pt] (6.,8.48)-- (3.98,8.48);
		\draw [dash pattern=on 2pt off 2pt] (3.98,8.48)-- (3.98,9.22);
		\draw [dash pattern=on 2pt off 2pt] (3.98,9.22)-- (4.,10.);
		\draw [dash pattern=on 2pt off 2pt] (3.12,10.28)-- (3.98,9.22);
		\draw [dash pattern=on 2pt off 2pt] (2.6,9.6)-- (3.98,9.22);
		\draw [dash pattern=on 2pt off 2pt] (3.12,10.28)-- (2.6,9.6);
		\draw (4.031552359486242,9.502599906980058) node[anchor=north west] {$l,u,r$};
		\draw (6.006612285785838,9.41691066509247) node[anchor=north west] {$v$};
		\draw (3.008420807842294,10.0050302314765) node[anchor=north west] {$L$};
		\draw (3.087042324067116,8.845683517584332) node[anchor=north west] {$R$};
		\draw [dash pattern=on 2pt off 2pt] (12.,10.)-- (14.,10.);
		\draw [dash pattern=on 2pt off 2pt] (14.,10.)-- (13.98,9.22);
		\draw [dash pattern=on 2pt off 2pt] (13.98,9.22)-- (14.,8.48);
		\draw [dash pattern=on 2pt off 2pt] (14.,8.48)-- (11.98,8.48);
		\draw [dash pattern=on 2pt off 2pt] (11.98,8.48)-- (11.98,9.22);
		\draw [dash pattern=on 2pt off 2pt] (11.98,9.22)-- (12.,10.);
		\draw [dash pattern=on 2pt off 2pt] (13.98,9.22)-- (14.9,10.32);
		\draw [dash pattern=on 4pt off 4pt] (13.98,9.22)-- (15.42,9.66);
		\draw [dash pattern=on 2pt off 2pt] (14.9,10.32)-- (15.42,9.66);
		\draw (12.000266144323993,9.432599906980058) node[anchor=north west] {$u$};
		\draw (12.761465421630708,9.532775213766935) node[anchor=north west] {$v,l,r$};
		\draw (14.542891846445562,10.147962505813732) node[anchor=north west] {$R$};
		\draw [dash pattern=on 2pt off 2pt] (2.66,8.42)-- (3.98,9.22);
		\draw [dash pattern=on 2pt off 2pt] (3.44,7.86)-- (3.98,9.22);
		\draw [dash pattern=on 2pt off 2pt] (2.66,8.42)-- (3.44,7.86);
		\draw (8.654102536581874,12.838560337733874) node[anchor=north west] {$M$};
		\draw (4.70415799076956,10.0550302314765) node[anchor=north west] {$M$};
		\draw (12.718182533719721,10.0550302314765) node[anchor=north west] {$M$};
		\draw [dash pattern=on 2pt off 2pt] (13.98,9.22)-- (15.44,8.52);
		\draw [dash pattern=on 2pt off 2pt] (14.78,7.92)-- (13.98,9.22);
		\draw [dash pattern=on 2pt off 2pt] (15.44,8.52)-- (14.78,7.92);
		\draw [dash pattern=on 2pt off 2pt] (15.44,8.52)-- (14.78,7.92);
		\draw [dash pattern=on 2pt off 2pt] (15.44,8.52)-- (14.78,7.92);
		\draw (14.521338055883508,8.817237308146387) node[anchor=north west] {$L$};
		\draw (8.682548746019819,11.18282315480661) node[anchor=north west] {$G$};
		\draw (4.618293442095093,8.37342849987477) node[anchor=north west] {$G'$};
		\draw (12.675250259382487,8.330496225537535) node[anchor=north west] {$G''$};
		
		\draw [fill=black] (8.02,12.78) circle (0.5pt);
		\draw [fill=black] (10.02,12.78) circle (0.5pt);
		\draw [fill=black] (8.,11.26) circle (0.5pt);
		\draw [fill=black] (10.02,11.26) circle (0.5pt);
		\draw [fill=black] (8.,12.) circle (2.0pt);
		\draw [fill=black] (10.,12.) circle (2.0pt);
		\draw [fill=black] (6.48,12.56) circle (0.5pt);
		\draw [fill=black] (6.48,11.48) circle (0.5pt);
		\draw [fill=qqqqff] (11.48,12.48) circle (0.5pt);
		\draw [fill=qqqqff] (11.46,11.46) circle (0.5pt);
		\draw [fill=black] (4.,10.) circle (0.5pt);
		\draw [fill=black] (6.,10.) circle (0.5pt);
		\draw [fill=black] (3.98,8.48) circle (0.5pt);
		\draw [fill=black] (6.,8.48) circle (0.5pt);
		\draw [fill=black] (3.98,9.22) circle (2.0pt);
		\draw [fill=black] (5.98,9.22) circle (2.0pt);
		\draw [fill=black] (3.12,10.28) circle (0.5pt);
		\draw [fill=black] (2.6,9.6) circle (0.5pt);
		\draw [fill=black] (12.,10.) circle (0.5pt);
		\draw [fill=black] (14.,10.) circle (0.5pt);
		\draw [fill=black] (11.98,8.48) circle (0.5pt);
		\draw [fill=black] (14.,8.48) circle (0.5pt);
		\draw [fill=black] (11.98,9.22) circle (2.0pt);
		\draw [fill=black] (13.98,9.22) circle (2.0pt);
		\draw [fill=black] (15.44,8.52) circle (0.5pt);
		\draw [fill=black] (14.78,7.92) circle (0.5pt);
		\draw [fill=qqqqff] (14.9,10.32) circle (0.5pt);
		\draw [fill=qqqqff] (15.42,9.66) circle (0.5pt);
		\draw [fill=black] (3.44,7.86) circle (0.5pt);
		\draw [fill=black] (2.66,8.42) circle (0.5pt);
		\end{tikzpicture}}
		\caption{The graphs $G,G',G''$ described in Lemma~\ref{singleBranch}.}\label{diagGGpGpp}
	\end{figure}
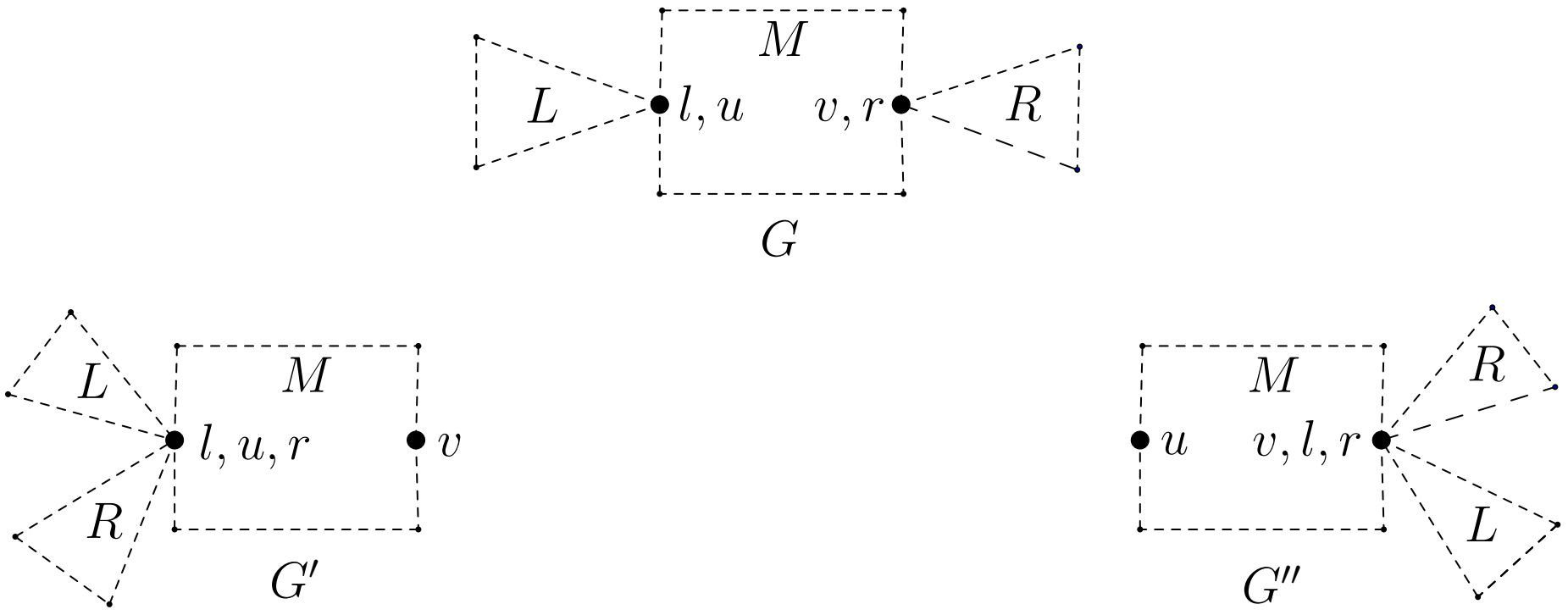
	
It holds that
\begin{align*} 
\N(G)&=\N(L)_l \cdot \N(M)_{u,v}\cdot \N(R)_r + \N(L)_l \cdot \N(M-v)_u \\
& + \N(M-u)_v \cdot \N(R)_r + \N(L-l) + \N(M-u-v) +\N(R-r)\,, \\
	\N(G') - \N(G)&= (\N(R)_r -1) \big(\N(L)_l \cdot \N(M-v)_u - \N(M-u)_v \big)\,,\\
	\N(G'') - \N(G)&= (\N(L)_l -1) \big(\N(R)_r \cdot \N(M-u)_v - \N(M-v)_u \big)\,,
	\end{align*}
	In particular, for $|V(L)|, ~|V(R)| >1$, we have
	\begin{align*}
&\N(G') > \N(G) ~~ \text{if and only if} ~~ \N(L)_l \cdot \N(M-v)_u \geq  \N(M-u)_v\,,\\ 
&\N(G'') > \N(G) ~~ \text{if and only if} ~~ \N(R)_r \cdot \N(M-u)_v \geq  \N(M-v)_u\,.
\end{align*}
In any case, there is $G^*\in \{G', G'' \}$ satisfying $\N(G^*) > \N(G)$.
\end{lemma}

\medskip

Based on the shape depicted in Figure~\ref{ShapeUnic}, we make the specialisation $L:=T_l$ and $M:=T_m$ (rooted at $v_l$ and $v_m$) in the above Lemma~\ref{singleBranch}, for $l\neq m$. Then the following observations from $G$ (see Figure~\ref{diagGGpGpp}) are immediate:
\begin{align*}
&d_{G''}(u_l, u'_l)=d_{G'}(u_l, u'_l)=d_L(u_l, u'_l)=d_G(u_l, u'_l) \quad \text{for all} \quad u_l, u'_l \in V(L)\,,\\
&d_{G''}(v_r, v'_r)=d_{G'}(v_r, v'_r)=d_R(v_r, v'_r) =d_G(v_r, v'_r) \quad \text{for all} \quad v_r, v'_r \in V(R)\,,\\
&d_{G''}(w_m, w'_m)=d_{G'}(w_m, w'_m)=d_M(w_m, w'_m)=d_G(w_m, w'_m) \quad \text{for all} \quad w_m, w'_m \in V(M)\,,
\end{align*}
while
\begin{align}\label{eq:A}
&d_{G'}(u_l, w_m)=d_G(u_l, w_m) \quad \text{for all} \quad u_l \in V(L),~ w_m \in V(M)\,, \nonumber\\
&{d_{G'}(u_l, v_r) = d_G(u_l, v_r) - d_M(u,v) \quad \text{for all} \quad u_l \in V(L), v_r \in V(R)} \,,\\
&d_{G'}(w_m, v_r)-d_G(w_m, v_r)=d_M(w_m, u) - d_M(w_m, v) \quad \text{for all} \quad w_m \in V(M), v_r \in V(R) \nonumber\,,
\end{align}
and
\begin{align}\label{eq:B}
&d_{G''}(w_m, v_r)=d_G(w_m, v_r) \quad \text{for all} \quad w_m \in V(M), v_r \in V(R) \nonumber \,,\\
&d_{G''}(u_l, w_m)-d_G(u_l, w_m)=d_M(v,w_m) - d_M(u, w_m) \quad \text{for all} \quad u_l \in V(L), w_m \in V(M) \,, \\
&d_{G''}(u_l, v_r) = d_G(u_l, v_r) - d_M(u,v) \quad \text{for all} \quad u_l \in V(L), v_r \in V(R) \nonumber \,.
\end{align}
Put it another way, distances between vertices, both of which belong to $L$ or to $R$ or to $M$ are preserved under the graph transformations $G$ to $G'$ and $G$ to $G''$ pictured in Figure~\ref{diagGGpGpp}. Distances are also preserved between any vertex of $L$ and any vertex of $M$ under $G$ to $G'$; the same holds between $R$ and $M$ under $G$ to $G''$.  As a consequence, under suitable assumptions, we can have
\begin{align*}
\diam(G)=\diam(G') \quad \text{if} \quad d_M(w_m, u) \leq d_M(w_m, v) \quad \text{for all} \quad w_m \in V(M)\backslash \{v\}\,,
\end{align*}
and 
\begin{align*}
\diam(G)=\diam(G'') \quad \text{if} \quad d_M(u,w_m) \geq d_M(v,w_m) \quad \text{for all} \quad w_m \in V(M)\backslash \{u\}\,.
\end{align*}

We now introduce the graphs that carry all the structure of a maximiser: a diametral path together with the
cycle.

\begin{definition}[Cores]\label{def:core}
Let $d\ge 2$ and $0\le i\le i+j\le d$. Start from the path $v_0v_1\cdots v_d$.
\begin{itemize}
\item If $j\ge 1$ and $l\ge \max\{j,2\}$ with $j+l\ge 3$, add a new path $v_i\,w_1\,w_2\cdots w_{l-1}\,v_{i+j}$. The
cycle $v_iv_{i+1}\cdots v_{i+j}w_{l-1}\cdots w_1$ has length $g=j+l$ and shares the $j+1$ vertices
$v_i,\dots,v_{i+j}$ with the path.
\item If $j=0$ and $l\ge 3$, add a cycle $v_i\,w_1\cdots w_{l-1}\,v_i$ of length $g=l$ through $v_i$.
\end{itemize}
The resulting unicyclic graph $K=K_d(i,j,l)$ is called a \emph{core}. It has $d+l$ vertices. We write
$a=v_i$, $b=v_{i+j}$ (so $a=b$ when $j=0$), $L=i$ and $R=d-i-j$ for the lengths of the two \emph{tails}
$v_0\cdots v_i$ and $v_{i+j}\cdots v_d$, $C$ for the cycle of $K$, and
\[
A_g=\N(C_g)_v=1+\binomt g2 ,\qquad B_{j,l}=1+\binomt j2+\binomt l2 .
\]
Because $l\ge j$, the path $v_0\cdots v_d$ is a shortest $v_0$--$v_d$ path of $K$, so $\diam(K)\ge d$; when
$l=j$ one checks at once that $\diam(K)=d$.
\end{definition}

The next lemma is the basic move behind the structure theorem: a branch that hangs from a vertex $p$ by a
single edge is pulled onto $p$, and the number of connected sets grows.

\begin{lemma}\label{lem:pull}
Let $G_1$ and $R$ be vertex disjoint connected graphs, $p\in V(G_1)$, $x\in V(R)$, and let $G$ be obtained from
$G_1\cup R$ by adding the edge $px$. Let $G^*$ be obtained from $G_1\cup R$ by identifying $x$ with $p$ and
attaching one new pendant edge at $p$. Then
\[
\N(G^*)-\N(G)=\bigl(\N(G_1)_p-1\bigr)\bigl(\N(R)_x-1\bigr).
\]
\end{lemma}

\begin{proof}
Put $\alpha=\N(G_1)_p$ and $h=\N(R)_x$. In $G$, the connected sets avoiding $p$ are those of $G_1-p$ and those
of $R$; a connected set containing $p$ is a connected set of $G_1$ through $p$, together with either nothing of
$R$ or a connected set of $R$ through $x$. Hence
$\N(G)=\N(G_1-p)+\N(R)+\alpha(1+h)$. In $G^*$ (with $x=p$ and the new pendant vertex $y$), the connected sets
avoiding $p$ are those of $G_1-p$, those of $R-x$ and $\{y\}$, and a connected set through $p$ is the union of a
connected set of $G_1$ through $p$ and a connected set of $R$ through $x$, with or without $y$:
$\N(G^*)=\N(G_1-p)+\N(R)-h+1+2\alpha h$. Subtracting gives $\alpha h-\alpha-h+1$.
\end{proof}

The second tool says that, once a connected graph $K$ is fixed, the best way to hang $k$ further vertices on a
set $X$ of allowed vertices of $K$ is to attach all of them as pendant edges at a single vertex of $X$.

\begin{lemma}\label{lem:hub}
Let $K$ be a connected graph with at least two vertices and $X\subseteq V(K)$ nonempty. For every $x\in X$
let $T_x$ be a tree rooted at $x$ (possibly a single vertex), and let $G$ be obtained from $K$ by identifying the
root of $T_x$ with $x$, for all $x\in X$. Put $k=\sum_{x\in X}(|V(T_x)|-1)$. Then
\[
\N(G)\le \max_{x\in X}\N\bigl(K^{(k)}_x\bigr),
\]
and equality holds only if $G=K^{(k)}_x$ for some $x\in X$, that is, only if all the $k$ vertices outside $K$
are pendant vertices adjacent to one and the same vertex of $X$.
\end{lemma}

\begin{proof}
Let $t_x=|V(T_x)|-1$, $\alpha_x=\N(T_x)_x$ and $\beta_x=\N(T_x-x)=\N(T_x)-\alpha_x$. A connected set of $G$
that misses $K$ lies in one forest $T_x-x$. A connected set $S$ of $G$ that meets $K$ meets it in a connected
set $U=S\cap V(K)$ of $K$, because each $T_x$ is attached to $K$ at $x$ only; and for $x\in U\cap X$ the
set $S\cap V(T_x)$ is a connected set of $T_x$ through $x$, while $S$ misses $T_x-x$ for $x\notin U$.
Therefore
\[
\N(G)=\sum_{x\in X}\beta_x+F(\alpha),\qquad F(y)=\sum_{U}\ \prod_{x\in U\cap X}y_x ,
\]
where $\alpha=(\alpha_x)_{x\in X}$, $F$ is defined for real vectors $y=(y_x)_{x\in X}$, and the sum runs over all
connected sets $U$ of $K$. The star has the largest number of subtrees among all
trees of the same order~\cite{szekely2005subtrees}, so $\N(T_x)\le 2^{t_x}+t_x$, that is $\beta_x\le 2^{t_x}+t_x-\alpha_x$. Also
$\alpha_x\le 2^{t_x}$, with equality if and only if every vertex of $T_x-x$ is adjacent to $x$.

$F$ is multilinear with nonnegative coefficients. Raise the coordinates $\alpha_x$ to $2^{t_x}$ one at a time.
Each step increases $F$ by $(2^{t_x}-\alpha_x)$ times $\sum_{U\ni x}\prod_{y\in (U\setminus\{x\})\cap X}y_y$,
where all current values $y_y$ are at least $1$; this factor is at least $2$, since $x$ lies in at least two
connected sets of $K$ ($\{x\}$ and $\{x,x'\}$ for a neighbour $x'$). Summing these increments over
$x\in X$, and writing $2^t$ for the vector $(2^{t_x})_{x\in X}$, we get
$F(2^t)-F(\alpha)\ge\sum_{x\in X}2\,(2^{t_x}-\alpha_x)$, because every $x\in X$ lies in at least two of the sets
$U$ (that is, $\sum_U\sum_{x\in U\cap X}c_x\ge 2\sum_{x\in X}c_x$ for nonnegative $c_x$). Hence
\[
\N(G)\le \sum_{x}\bigl(2^{t_x}+t_x-\alpha_x\bigr)+F(2^{t})-2\sum_x\bigl(2^{t_x}-\alpha_x\bigr)
 = k+\Phi(t)-\sum_x\bigl(2^{t_x}-\alpha_x\bigr),
\]
where $\Phi(t)=F(2^t)=F\bigl((2^{t_x})_{x\in X}\bigr)=\sum_U 2^{\sum_{x\in U\cap X}t_x}$. As a function of the real
vector $t$, $\Phi$ is a sum of exponentials of linear functions, hence convex. The vector $t$ lies in the
simplex $\{t\in\mathbb R_{\ge 0}^X:\sum t_x=k\}$, whose vertices are the vectors $ke_x$. If $t$ has two
positive coordinates, write $t=\sum_x (t_x/k)(ke_x)$; Jensen's inequality gives
$$\Phi(t)\le \sum_x (t_x/k)\Phi(ke_x)\le\max_x\Phi(ke_x)\,,$$ and the first inequality is strict, because the term
$U=\{x\}$ contributes $2^{t_x}$ and $2^{t_x}<(t_x/k)2^k+(1-t_x/k)$ when $0<t_x<k$. Finally
$\N(K^{(k)}_x)=k+\Phi(ke_x)$ by the same decomposition (there $T_x$ is a star with $k$ leaves). So
$\N(G)\le\max_x\N(K^{(k)}_x)$, and equality forces $\alpha_x=2^{t_x}$ for all $x$ and $t=ke_x$ for some $x$, that
is, $G=K^{(k)}_x$.
\end{proof}

The following lemma tells which vertices of a core may carry pendant edges without changing the diameter.

\begin{lemma}\label{lem:hubdiam}
Let $K=K_d(i,j,l)$ be a core with $d\ge 2$ and $\diam(K)=d$, let $k\ge 1$ and $u\in V(K)$. Then $K^{(k)}_u\in\U(d+l+k,d)$ if and only if
$\ecc_K(u)\le d-1$.
\end{lemma}

\begin{proof}
$K$ is an isometric subgraph of $K^{(k)}_u$, each new pendant vertex has eccentricity $1+\ecc_K(u)$, and two new
pendant vertices are at distance $2\le d$.
\end{proof}

We can now describe every maximiser.

\begin{theorem}[Structure of the maximisers]\label{thm:structure}
Let $d\ge 2$, $n\ge d+2$, let $G\in\U(n,d)$ be a maximiser with cycle $C$ of length $g$, and let
$P=v_0v_1\cdots v_d$ be any diametral path of $G$. Then:
\begin{enumerate}
\item[(a)] $P$ meets $C$, and $P\cap C$ is a subpath $v_iv_{i+1}\cdots v_{i+j}$ with $0\le j\le g-j$;
\item[(b)] $G=K^{(k)}_u$, where $K=P\cup C$ is the core $K_d(i,j,g-j)$, $k=n-|V(K)|$, and, if $k\ge 1$, $u$
is a vertex of $K$ with $\ecc_K(u)\le d-1$.
\end{enumerate}
Consequently, $\max_{G\in\U(n,d)}\N(G)$ is the largest of the numbers $\N(K^{(n-d-l)}_u)$, over all cores
$K=K_d(i,j,l)$ with $\diam(K)=d$ and $d+l\le n$, and all vertices $u$ of $K$ with $\ecc_K(u)\le d-1$
(any $u$ when $n=d+l$).
\end{theorem}

\begin{proof}
(a) Suppose that $P$ and $C$ are disjoint. Take a shortest path $Q$ from $V(C)$ to $V(P)$, let $p=v_i$ be its
end on $P$ and $x$ the neighbour of $p$ on $Q$. Let $R$ be the component of $G-p$ that contains $x$; it contains
$C$. No vertex of $P$ lies in $R$: otherwise a path in $R$ from $x$ to the first vertex $v_r$ of $P$ on it,
the subpath of $P$ from $v_r$ to $p$ and the edge $px$ would form a cycle through $p\notin V(C)$. For the same
reason $x$ is the only neighbour of $p$ in $R$. Hence $G$ is obtained from $G_1=G-V(R)$ (which contains $P$) and $R$ by
adding the edge $px$, as in Lemma~\ref{lem:pull}.

Every path from $R$ to $G_1$ uses the edge $xp$. If $p=v_0$ we would get $d_G(x,v_d)=d+1$, and similarly
$p\ne v_d$; so $1\le i\le d-1$. For $z\in V(G_1)$ we have $d_{G_1}(p,z)=d_G(x,z)-1\le d-1$, and for $y\in V(R)$
we have $d_R(x,y)=d_G(y,v_0)-1-i\le d-2$. Let $G^*$ be the graph of Lemma~\ref{lem:pull}. It is unicyclic of
order $n$; distances inside $G_1$ and inside $R$ are unchanged, distances between them decrease by one, and the
new pendant vertex has eccentricity at most $1+\max\{d-1,d-2\}=d$. Since $d_{G^*}(v_0,v_d)=d$, we get
$G^*\in\U(n,d)$. Now $\N(G_1)_p\ge 2$ ($p$ has the neighbour $v_{i-1}$ in $G_1$) and $\N(R)_x\ge 3$ ($R$ is
connected with at least three vertices), so $\N(G^*)>\N(G)$ by Lemma~\ref{lem:pull}, a contradiction.

So $P$ meets $C$. If $P$ left $C$ at some vertex and came back to $C$ later, the part of $P$ outside $C$
together with an arc of $C$ would form a second cycle. Hence $P\cap C$ is a subpath $v_i\cdots v_{i+j}$, and
$j\le g-j$ because $P$ is a shortest path and the other arc of $C$ between $v_i$ and $v_{i+j}$ has $g-j$ edges.

(b) $K=P\cup C$ is connected and contains the cycle, so every component of $G-V(K)$ is joined to $K$ by exactly
one edge (two such edges would close a second cycle). Thus $G$ is obtained from $K$ by attaching rooted trees
$T_x$ at the vertices $x$ of $K$, and $K$ is an isometric subgraph of $G$, so $\diam(K)=d$. If $T_x$ is not
trivial, a neighbour $y$ of $x$ in $T_x$ satisfies $d_G(y,z)=1+d_K(x,z)$ for all $z\in V(K)$, so
$\ecc_K(x)\le d-1$. If $k=0$, then $G=K$. Otherwise let $X=\{x\in V(K):\ecc_K(x)\le d-1\}$; it is nonempty, as
it contains every $x$ with $T_x$ nontrivial. By Lemma~\ref{lem:hubdiam} every $K^{(k)}_x$ with $x\in X$ lies in
$\U(n,d)$, so Lemma~\ref{lem:hub} and the maximality of $G$ give $G=K^{(k)}_u$ for some $u\in X$. The last sentence follows from (a), (b) and Lemma~\ref{lem:hubdiam}.
\end{proof}

Once the core and the vertex carrying the pendant edges are known, the number of connected sets follows from a
simple count.

\begin{corollary}\label{cor:formula}
For every graph $H$, vertex $u$ and $k\ge 0$,
\[
\N\bigl(H^{(k)}_u\bigr)=\N(H)+k+(2^k-1)\,\N(H)_u .
\]
\end{corollary}

\begin{proof}
The connected sets avoiding $u$ are those of $H-u$ and the $k$ new leaves; those through $u$ are the connected
sets of $H$ through $u$, each with any subset of the new leaves.
\end{proof}

\begin{remark}
Two natural guesses about the maximisers fail. (F1) The cycle of a maximiser may have two vertices outside
every diametral path: when $l=j$, a shorter cycle would be a shortcut and the diameter would drop. This happens
for the maximisers of order $d+3$ for $d\ge 7$, and for $S_{n,d}$ for $d\ge 13$ (Section~\ref{sec:large}).
(F2) For even $d$, the pendant edges are not at $v_{\lceil (d-2)/2\rceil}$ in general (the graph $G_{n,d}$ of
Section~\ref{sec:small}): this holds only for $n=d+3$ and $d\in\{4,6\}$ (Table~\ref{tab:small}). for the two cores $K=K_d(d/2,2,2)$ and $K'=K_d(d/2-1,2,2)$ we have
$\N(K)_{v_{d/2}}=\N(K')_{v_{d/2-1}}+1$ (Lemma~\ref{lem:QS}) and $\N(K)=\N(K')-2$, so with $k$ pendant edges
$\N(Q_{n,d})-\N(G_{n,d})=2^k-3$, which is positive from $n=d+4$ on.
\end{remark}

\section{Connected sets of a core}\label{sec:core}

In this section we count, in closed form, the connected sets of a core and those through each of its vertices.
We first need the number of connected sets of a cycle that contain up to three given vertices.

\begin{lemma}\label{lem:three}
Let $x,y,z$ be vertices of the cycle $C_g$, not necessarily distinct, which cut the cycle into three arcs with
$g_1,g_2,g_3$ edges ($g_1+g_2+g_3=g$). Then
\[
\N(C_g)_{x,y,z}=1+\binomt{g_1}{2}+\binomt{g_2}{2}+\binomt{g_3}{2}.
\]
In particular $\N(C_g)_x=A_g$ and $\N(C_g)_{x,y}=1+\binom{\delta}{2}+\binom{g-\delta}{2}$ when $x,y$ are joined by
arcs with $\delta$ and $g-\delta$ edges (Lemmas~\ref{cyclev} and~\ref{lem:basicCycle}).
\end{lemma}

\begin{proof}
A connected set containing $x,y,z$ is either $V(C_g)$, or its complement is a nonempty set of consecutive
inner vertices of one of the three arcs; an arc with $g_t$ edges has $g_t-1$ inner vertices and
$\binom{g_t}{2}$ such sets.
\end{proof}

These counts give the number of connected sets of a core, and of those through each of its vertices.

\begin{lemma}\label{lem:core}
Let $K=K_d(i,j,l)$, $g=j+l$, $A=A_g$, $B=B_{j,l}$, $L=i$, $R=d-i-j$.
\begin{enumerate}
\item[(i)] If $j\ge 1$:\quad $\N(K)=\binom{L+1}{2}+\binom{R+1}{2}+g^2-g+1+(L+R)A+LRB$.\\
If $j=0$:\quad $\N(K)=\binom{L+1}{2}+\binom{R+1}{2}+g^2-g+1+(LR+L+R)A$.
\item[(ii)] For a vertex $u$ of the cycle: if $j\ge 1$,
\[
\N(K)_u=A+L\,\N(C)_{u,a}+R\,\N(C)_{u,b}+LR\,\N(C)_{u,a,b};
\]
in particular $\N(K)_a=(L+1)(A+BR)$ and $\N(K)_b=(R+1)(A+BL)$. If $j=0$,
$\N(K)_u=A+(LR+L+R)\,\N(C)_{u,a}$, in particular $\N(K)_a=(L+1)(R+1)A$.
\item[(iii)] For a vertex $u=v_m$ of the left tail ($m<i$): $\N(K)_u=(m+1)(i-m+Y_a)$, where $Y_a=A+BR$ if
$j\ge 1$ and $Y_a=A(R+1)$ if $j=0$. Symmetrically, for $m>i+j$:
$\N(K)_{v_m}=(d-m+1)(m-i-j+Y_b)$ with $Y_b=A+BL$ ($j\ge1$), $Y_b=A(L+1)$ ($j=0$).
\end{enumerate}
\end{lemma}

\begin{proof}
A connected set $S$ of $K$ that meets $C$ meets it in a connected set $T$ of $C$; if $a\in T$ it may contain any
of the $L+1$ segments $v_{i'}\cdots v_i$ ($0\le i'\le i$) of the left tail, and if $b\in T$ any of the $R+1$
segments of the right tail (when $j=0$ both tails hang at $a$). So $S$ is counted with the weight
$(L+1)^{[a\in T]}(R+1)^{[b\in T]}=1+L[a\in T]+R[b\in T]+LR[a,b\in T]$, which gives (ii) and, summed over all $T$
($\N(C_g)=g^2-g+1$ by Lemma~\ref{cyclev}), the second part of (i); the sets missing $C$ are the $\binom{L+1}2+\binom{R+1}2$
segments inside the two tails. For $u=a$ use $\N(C)_{a,a}=A$ and $\N(C)_{a,a,b}=\N(C)_{a,b}=B$ (Lemma~\ref{lem:three}).
(iii) The connected sets through $v_m$ are the $(m+1)(i-m)$ segments of $v_0\cdots v_{i-1}$ through $v_m$, and
the sets $v_{m'}\cdots v_{i-1}\cup S'$, $m'\le m$, with $S'$ a connected set of $K-\{v_0,\dots,v_{i-1}\}$ through
$a$; there are $Y_a$ of the latter by (ii) with $L=0$.
\end{proof}

For example, $\N(K_d(i,2,2))_{v_i}=(i+1)(3(d-i)+1)$ and $\N(K_d(i,3,3))_{v_i}=(i+1)(7(d-i)-5)$.

\section{The maximisers for large order}\label{sec:large}

By Theorem~\ref{thm:structure} and Corollary~\ref{cor:formula}, every maximiser of $\U(n,d)$ has the form
$K^{(n-d-l)}_u$, and
\begin{equation}\label{eq:psi}
\N\bigl(K^{(n-d-l)}_u\bigr)=2^{\,n-d}\,\psi(K,u)+\N(K)-\N(K)_u+n-d-l,\qquad
\psi(K,u)=\frac{\N(K)_u}{2^{l}} .
\end{equation}
For fixed $d$ the cycle length satisfies $\lfloor g/2\rfloor\le d$, so there are only finitely many pairs
$(K,u)$; for large $n$, the pairs with the largest $\psi$ win.

\begin{definition}\label{def:QS}
For $d\ge 3$ let $h=\lfloor d/2\rfloor$ and $Q_{n,d}=K_d(h,2,2)^{(n-d-2)}_{v_h}$ ($n\ge d+2$): the path
$v_0\cdots v_d$, a vertex $w$ adjacent to $v_h$ and $v_{h+2}$, and $n-d-2$ pendant edges at $v_h$.
For $d\ge 4$ let $h'=\lfloor (d-1)/2\rfloor$ and $S_{n,d}=K_d(h',3,3)^{(n-d-3)}_{v_{h'}}$ ($n\ge d+3$): the path, a
path $v_{h'}w_1w_2v_{h'+3}$ (so a $6$-cycle sharing $v_{h'},\dots,v_{h'+3}$ with the path), and $n-d-3$ pendant
edges at $v_{h'}$; see Figure~\ref{fig:QS}. Put
\[
\psi_Q(d)=\tfrac14(h+1)\bigl(3\lceil d/2\rceil+1\bigr),\qquad
\psi_S(d)=\tfrac18(h'+1)\bigl(7(d-h')-5\bigr).
\]
\end{definition}

\begin{figure}[ht]
\centering
\begin{tikzpicture}[scale=0.62,every node/.style={circle,fill,inner sep=1.2pt}]
\foreach \x in {0,...,8} \node (a\x) at (\x,0) {};
\draw (a0)--(a8);
\node (w) at (5,-1.2) {};
\draw (a4)--(w)--(a6);
\foreach \t in {60,80,100,120} \draw (a4)--++(\t:1.1) node {};
\node[draw=none,fill=none] at (4,-0.45) {\scriptsize $v_4$};
\node[draw=none,fill=none] at (0,-0.45) {\scriptsize $v_0$};
\node[draw=none,fill=none] at (8,-0.45) {\scriptsize $v_8$};
\node[draw=none,fill=none] at (4,-2.2) {$Q_{14,8}$};
\begin{scope}[xshift=11cm]
\foreach \x in {0,...,14} \node (b\x) at (0.62*\x,0) {};
\draw (b0)--(b14);
\node (u1) at (0.62*6.6,-1.1) {};
\node (u2) at (0.62*8.4,-1.1) {};
\draw (b6)--(u1)--(u2)--(b9);
\foreach \t in {60,80,100,120} \draw (b6)--++(\t:1.1) node {};
\node[draw=none,fill=none] at (0.62*6,-0.45) {\scriptsize $v_6$};
\node[draw=none,fill=none] at (0,-0.45) {\scriptsize $v_0$};
\node[draw=none,fill=none] at (0.62*14,-0.45) {\scriptsize $v_{14}$};
\node[draw=none,fill=none] at (0.62*7,-2.2) {$S_{21,14}$};
\end{scope}
\end{tikzpicture}
\caption{The large-order maximisers $Q_{14,8}$ (diameter $8$) and $S_{21,14}$ (diameter $14$).}
\label{fig:QS}
\end{figure}
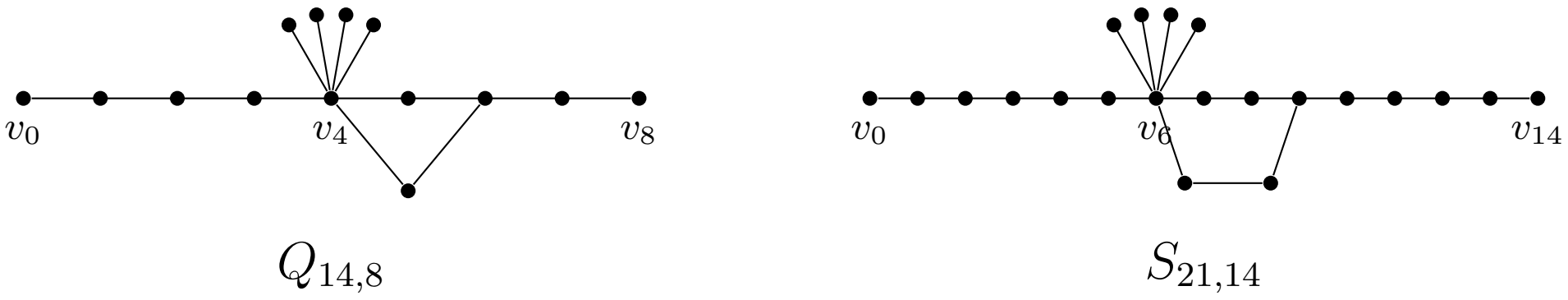

The next lemma finds the best vertex for the pendant edges on the two leading cores and compares the two; it
explains the switch from $Q_{n,d}$ to $S_{n,d}$ at $d=13$.

\begin{lemma}\label{lem:QS}
\begin{enumerate}
\item[(a)] For $0\le i\le d-2$, $(i+1)(3(d-i)+1)$ is largest only at $i=\lfloor d/2\rfloor$, where it equals
$4\psi_Q(d)$.
\item[(b)] For $0\le i\le d-3$, $(i+1)(7(d-i)-5)$ is largest only at $i=\lfloor (d-1)/2\rfloor$, where it equals
$8\psi_S(d)$.
\item[(c)] $\psi_Q(d)>\psi_S(d)$ for $4\le d\le 12$, $\psi_Q(13)=\psi_S(13)=77/2$, and $\psi_Q(d)<\psi_S(d)$
for $d\ge 14$.
\end{enumerate}
\end{lemma}

\begin{proof}
(a) The difference of consecutive values is $-6i+3d-5$, positive for $i<\lfloor d/2\rfloor$ and negative from
$i=\lfloor d/2\rfloor$ on. (b) The difference is $-14i+7d-19$, positive for $i<\lfloor (d-1)/2\rfloor$ and
negative from there on. (c) $8(\psi_Q-\psi_S)$ equals $-m^2+6m+2$ for $d=2m$ and $(m+1)(6-m)$ for $d=2m+1$.
\end{proof}

To rule out all the other cores, we need upper bounds on $\N(K)_u$ in terms of $d$ and the cycle data alone.

\begin{lemma}\label{lem:bounds}
Let $K=K_d(i,j,l)$ be a core, $u$ a vertex of $K$, $g=j+l$, $A=A_g$, $B=B_{j,l}$ and $s=d-j=L+R$.
\begin{enumerate}
\item[(i)] If $j\ge 1$ and $u\in\{a,b\}$: \ $\N(K)_u\le \dfrac{(A+B(s+1))^2}{4B}$.
\item[(ii)] If $j\ge 1$ and $u\in V(C)\setminus\{a,b\}$: \ $\N(K)_u\le A+s(A-1)+\dfrac{(B-1)s^2}{4}$.
\item[(iii)] If $j\ge 1$ and $u=v_m$ is on the left tail ($m<i$), let $Y=A+BR$. If $Y\ge i$ then
$\N(K)_a-\N(K)_u\ge (i-m)(Y-i)\ge 0$; if $Y\le i-1$ then
\[
\N(K)_u\le \Bigl(\frac{Bs+A+1}{B+1}\Bigr)^2\le s^2 .
\]
The right tail is symmetric (with $b$, $L$ and $Y=A+BL$).
\item[(iv)] If $j=0$: \ $\N(K)_u\le \max\bigl\{\tfrac14 A(d+2)^2,\ (d-1)^2\bigr\}$.
\item[(v)] If $j\ge 1$: \ $\N(K)_u\le\max\bigl\{A(s+1)+\tfrac14B(s+1)^2,\ s^2\bigr\}$.
\end{enumerate}
\end{lemma}

\begin{proof}
(i) $\N(K)_a=(L+1)(A+BR)=\frac1B\,(B(L+1))(A+BR)\le \frac1{4B}(B(L+1)+A+BR)^2$, and the same for $b$.\\
(ii) For $u\ne a$ the set $\{u\}$ is counted in $\N(C)_u$ but not in $\N(C)_{u,a}$, so $\N(C)_{u,a}\le A-1$, and
likewise $\N(C)_{u,b}\le A-1$. The vertex $u$ splits an arc between $a$ and $b$ with $t\ge 2$ edges into arcs with
$t',t''\ge1$ edges, and $\binom{t'}2+\binom{t''}2=\binom t2-t't''\le\binom t2-1$, so $\N(C)_{u,a,b}\le B-1$ by
Lemma~\ref{lem:three}. Use Lemma~\ref{lem:core}(ii) and $LR\le s^2/4$.\\
(iii) Here $Y=Y_a$. If $Y\ge i$, then
$\N(K)_a-\N(K)_u=(i+1)Y-(m+1)(i-m+Y)=(i-m)(Y-m-1)\ge(i-m)(Y-i)$. If $Y\le i-1$, then
$(m+1)(i-m+Y)\le\frac14(i+1+Y)^2$; from $A+BR\le i-1=s-R-1$ we get $R\le (s-1-A)/(B+1)$ and
$i+1+Y=s+1+A+(B-1)R\le 2(Bs+A+1)/(B+1)$; also $i+1+Y\le 2i\le 2s$.\\
(iv) For $u=a$, $\N(K)_a=(L+1)(R+1)A\le A(d+2)^2/4$; for other cycle vertices $\N(K)_u\le\N(K)_a$ since
$\N(C)_{u,a}\le A$. For $u$ on a tail, the argument of (iii) with $Y=A(R+1)$ gives $\N(K)_u\le\N(K)_a$ or
$\N(K)_u\le i^2$, and $i\le d-1$ because the cycle vertex opposite to $a$ is at distance
$i+\lfloor g/2\rfloor\le d$ from $v_0$ (the right tail is symmetric).\\
(v) $\N(K)_a=(L+1)A+B(L+1)R\le A(s+1)+B(s+1)^2/4$, the same for $b$, and the bounds in (ii), (iii) are not larger.
\end{proof}

We now find the pairs $(K,u)$ with the largest leading coefficient $\psi(K,u)$ in \eqref{eq:psi}.

\begin{proposition}\label{prop:psi}
Let $d\ge 3$. Among all cores $K$ with $\diam(K)=d$ and all vertices $u$ of $K$ with $\ecc_K(u)\le d-1$, the
largest value of $\psi(K,u)$ is $\max\{\psi_Q(d),\psi_S(d)\}$ (only $\psi_Q(3)=7/2$ for $d=3$). It is attained
only by $(K_d(\lfloor d/2\rfloor,2,2),v_{\lfloor d/2\rfloor})$ when $3\le d\le 12$, only by
$(K_d(\lfloor (d-1)/2\rfloor,3,3),v_{\lfloor (d-1)/2\rfloor})$ when $d\ge 14$, and by both when $d=13$, up to the
reflection $v_t\leftrightarrow v_{d-t}$ of the path.
\end{proposition}

\begin{proof}
Both pairs are admissible: $l=j$ gives $\diam(K)=d$, and the hubs have eccentricity $\lceil d/2\rceil$ and
$d-\lfloor (d-1)/2\rfloor$, both at most $d-1$.

\emph{The case $d\ge 25$.} Put $\tau(d)=(7d^2+4d-3)/32$; then $\psi_S(d)\ge\tau(d)$ (equality for odd $d$). We
show that every other pair has $\psi<\tau(d)$. By Lemma~\ref{lem:QS}, among the pairs with $(j,l)=(2,2)$ or
$(3,3)$ and $u\in\{a,b\}$ only the stated one and its reflection reach $\psi_S(d)$, since $\psi_Q(d)<\psi_S(d)$.
\begin{itemize}
\item $l\ge5$, $j\ge 1$: by Lemma~\ref{lem:bounds}(v), with $g\le 2l$, $A\le 1+\binom{2l}{2}$, $B\le1+2\binom l2$ and
$s+1\le d$,
$\psi\le \beta_l(d):=\max\{(2l^2-l+1)d+\frac14(l^2-l+1)d^2,\ d^2\}/2^l$. Both coefficients decrease in $l$ for
$l\ge3$, and $\beta_5(d)<\tau(d)$ is $7d^2-168d-12>0$, true for $d\ge 25$.
\item $j=0$: $A_g/2^g\le 1/2$, so Lemma~\ref{lem:bounds}(iv) gives $\psi\le\max\{(d+2)^2/8,(d-1)^2/8\}$, and
$(d+2)^2/8<\tau(d)$ is $3d^2-12d-19>0$.
\item $l\le4$, $u\in\{a,b\}$, $(j,l)\ne(2,2),(3,3)$: by Lemma~\ref{lem:bounds}(i), $\psi<\tau(d)$ reduces to
$3d^2-12d-19>0$ for $(1,2)$, $12d^2-40d-61>0$ for $(1,3)$, $10d^2-40d-51>0$ for $(2,3)$, $49d^2-98d-163>0$ for $(1,4)$,
$3d^2-4d-7>0$ for $(2,4)$, $40d^2+40d-64>0$ for $(3,4)$ and $13d^2+364d-178>0$ for $(4,4)$.
\item $l\le4$, $u\in V(C)\setminus\{a,b\}$: by Lemma~\ref{lem:bounds}(ii); the worst case is $(3,3)$, where
$\psi<\tau(d)$ reduces to $d^2-20d+59>0$, true for $d\ge 17$; the other eight pairs $(j,l)$ need at most $d\ge 9$.
\item $u$ on a tail: by Lemma~\ref{lem:bounds}(iii) either $\N(K)_u\le\N(K)_a$ or $\N(K)_b$ (covered above; for
the core of $S_{n,d}$ the inequality is strict, because there $Y=16+7R>i$), or
$\psi\le (3d+2)^2/64$ for $(2,2)$, $\psi\le(2d+3)^2/36$ for $(1,2)$ and $\psi\le (d-1)^2/8$ for $l\ge3$; each is
below $\tau(d)$ for $d\ge 4$.
\end{itemize}
All these polynomial inequalities hold for $d\ge 25$ (they are also checked numerically for $25\le d\le 20000$ in
Part~D of the script \texttt{verify\_diameter.py}).

\emph{The case $3\le d\le 24$} is checked by computer (Part~C of the script): all cores with $l\le l_0(d)$ and all
admissible hubs are listed with the exact values of Lemma~\ref{lem:core}, and the bounds $\beta_l(d)$ and
Lemma~\ref{lem:bounds}(iv) exclude $l>l_0(d)$ (here $l_0(d)\le 6$).
\end{proof}

The main theorem follows.

\begin{theorem}\label{thm:main}
Let $d\ge 3$. There is $n_0(d)$ such that for every $n\ge n_0(d)$ the unique maximiser in $\U(n,d)$ is
\[
Q_{n,d}\ \text{ if } 3\le d\le 12,\qquad S_{n,d}\ \text{ if } d\ge 13 .
\]
With $h=\lfloor d/2\rfloor$, $h'=\lfloor (d-1)/2\rfloor$, $k=n-d-2$ and $k'=n-d-3$,
\begin{align*}
\N(Q_{n,d})&=\binomt{h+1}2+\binomt{d-h-1}2+7d-1+3h(d-h-2)+k+(2^k-1)(h+1)\bigl(3(d-h)+1\bigr),\\
\N(S_{n,d})&=\binomt{h'+1}2+\binomt{d-h'-2}2+16d-17+7h'(d-h'-3)+k'\\
\qquad & +(2^{k'}-1)(h'+1)\bigl(7(d-h')-5\bigr).
\end{align*}
For $3\le d\le 24$ the least such $n_0(d)$ is given in Table~\ref{tab:n0}.
\end{theorem}

\begin{proof}
By Theorem~\ref{thm:structure} every maximiser is $K^{(n-d-l)}_u$ for one of finitely many pairs $(K,u)$. Let
$(K_W,u_W)$ be the pair of $Q_{n,d}$ ($d\le12$) or $S_{n,d}$ ($d\ge13$). For any other pair with
$\psi(K,u)<\psi(K_W,u_W)$, the difference of the two values \eqref{eq:psi} is $2^{n-d}$ times a positive number
plus a constant, hence positive for all large $n$, and it increases with $n$. By
Proposition~\ref{prop:psi} the only other pairs with the same $\psi$ are the reflection (the same graph) and,
for $d=13$, the pair of $Q_{n,13}$; for these two, \eqref{eq:psi} and Lemma~\ref{lem:core} give
$\N(S_{n,13})-\N(Q_{n,13})=(390-308+n-16)-(216-154+n-15)=19>0$. The formulas are Lemma~\ref{lem:core}(i),
(ii) and Corollary~\ref{cor:formula}. The values of $n_0(d)$ come from Part~E of the script: every pair $(K,u)$
with $l\le 14$ is compared exactly with the winner for $n-d\le 200$ (once the winner is ahead it stays ahead),
and the cores with $l>14$ are excluded at their first order $n=d+l$ by Lemma~\ref{lem:bounds} and
$\N(K)\le\frac14(d+2)^2(g^2-g+3)$ (from Lemma~\ref{lem:core}(i)).
\end{proof}

\begin{table}[ht]
\centering
\small
\begin{tabular}{l*{11}{c}}
\toprule
$d$ & 3 & 4 & 5 & 6 & 7 & 8 & 9 & 10 & 11 & 12 & 13\\
$n_0(d)-d$ & 2 & 4 & 2 & 4 & 4 & 4 & 4 & 5 & 5 & 7 & 6\\
\midrule
$d$ & 14 & 15 & 16 & 17 & 18 & 19 & 20 & 21 & 22 & 23 & 24\\
$n_0(d)-d$ & 3 & 6 & 3 & 6 & 3 & 6 & 3 & 6 & 3 & 6 & 3\\
\bottomrule
\end{tabular}
\caption{The least $n_0(d)$ in Theorem~\ref{thm:main}: $Q_{n,d}$ ($d\le 12$) or $S_{n,d}$ ($d\ge13$) is the
unique maximiser for every $n\ge n_0(d)$, and $n_0(d)$ is the least value with this property ($n\ge d+2$).}
\label{tab:n0}
\end{table}

\section{Small values of $n-d$}\label{sec:small}

Theorem~\ref{thm:structure} reduces every pair $(n,d)$ to a finite comparison of the numbers
$\N(K^{(n-d-l)}_u)$, which Lemma~\ref{lem:core} gives in closed form. Doing this for all $n$ up to $d+12$ and
using Table~\ref{tab:n0} beyond, we obtain the complete answer for $3\le d\le 24$. Besides $Q_{n,d}$ and
$S_{n,d}$, four more graphs occur:
\begin{itemize}
\item $Z_d=K_d(d/2-1,2,2)$ for even $d$, order $d+2$: the $4$-cycle in the middle of the path (Theorem~\ref{thm:n=d+2};
for odd $d$ the middle $4$-cycle gives $Q_{d+2,d}$);
\item $Y_d=K_d((d-3)/2,3,3)$ for odd $d$, order $d+3$: the $6$-cycle in the middle of the path (for even $d$ the
middle $6$-cycle gives $S_{d+3,d}$);
\item $G_{n,d}=K_d(d/2-1,2,2)^{(n-d-2)}_{v_{d/2-1}}$ for even $d$: the $4$-cycle of $Z_d$ with the pendant
edges at its first vertex on the path;
\item $S'_{n,d}=K_d((d-3)/2,3,3)^{(n-d-3)}_{v_{(d-3)/2}}$ for odd $d$: the $6$-cycle of $Y_d$ with the pendant
edges at its first vertex on the path.
\end{itemize}

\begin{theorem}\label{thm:small}
For $3\le d\le 24$ and $n\ge d+2$ the maximisers in $\U(n,d)$ are those of Table~\ref{tab:small}. The maximiser
is unique except for odd $d\ge 13$ and $n=d+5$, where $S_{n,d}$ and $S'_{n,d}$ tie.
\end{theorem}

\begin{proof}
Part~E of the script, by Theorem~\ref{thm:structure} (exact values for $n-d\le 12$, every core with $l\le 14$,
larger cores excluded as in the proof of Theorem~\ref{thm:main}), and Table~\ref{tab:n0} for $n-d>12$.
Independently, the table agrees with an exhaustive search over all unicyclic graphs with $n\le 16$, and over all
unicyclic graphs with $n-d\le 5$ and $n\le 20$; Part~B of the script checks Theorem~\ref{thm:structure} itself
against all unicyclic graphs with $n\le 13$.
\end{proof}

\begin{table}[ht]
\centering
\small
\begin{tabular}{l|cccccc}
\toprule
$n-d$ & 2 & 3 & 4 & 5 & 6 & $\ge 7$\\
\midrule
$d=3$ & $Q$ & $Q$ & $Q$ & $Q$ & $Q$ & $Q$\\
$d=4,6$ & $Z_d$ & $G_{n,d}$ & $Q$ & $Q$ & $Q$ & $Q$\\
$d=5$ & $Q$ & $Q$ & $Q$ & $Q$ & $Q$ & $Q$\\
$d=7,9$ & $Q$ & $Y_d$ & $Q$ & $Q$ & $Q$ & $Q$\\
$d=8$ & $Z_d$ & $S$ & $Q$ & $Q$ & $Q$ & $Q$\\
$d=10$ & $Z_d$ & $S$ & $S$ & $Q$ & $Q$ & $Q$\\
$d=11$ & $Q$ & $Y_d$ & $S'$ & $Q$ & $Q$ & $Q$\\
$d=12$ & $Z_d$ & $S$ & $S$ & $S$ & $S$ & $Q$\\
odd $d$, $13\le d\le 23$ & $Q$ & $Y_d$ & $S'$ & $S,\,S'$ & $S$ & $S$\\
even $d$, $14\le d\le 24$ & $Z_d$ & $S$ & $S$ & $S$ & $S$ & $S$\\
\bottomrule
\end{tabular}
\caption{The maximisers in $\U(n,d)$ for $3\le d\le 24$ ($Q=Q_{n,d}$, $S=S_{n,d}$, $S'=S'_{n,d}$).}
\label{tab:small}
\end{table}

\begin{remark}
The last two rows suggest that the same pattern holds for every $d\ge 13$, with $n_0(d)=d+6$ for odd $d$ and
$n_0(d)=d+3$ for even $d$. Proving this for all $d$ would need the lower order terms of \eqref{eq:psi} for the
competing cores, in the same way as Lemma~\ref{lem:bounds} handles the leading term.
\end{remark}

\section{Diameter three}\label{case:diam3}

For $d=3$, Theorem~\ref{thm:main} gives the banner graph $Q_{n,3}$, a $4$-cycle with $n-4$ pendant edges at one
vertex, with $\N(Q_{n,3})=n+2+7\cdot 2^{\,n-4}$, as the unique maximiser for every $n\ge 5$ (Table~\ref{tab:n0}).
For $n\ge 6$ this also follows from~\cite{Audacegenral2018}: the banner graph has the second largest number of connected sets among
all unicyclic graphs of order $n$, and the largest one (a triangle with $n-3$ pendant edges at one vertex) has
diameter $2$. (For $n=5$, several unicyclic graphs share the largest value, and Table~\ref{tab:small} covers
this case.)

\section*{Statements and Declarations}

The authors did not receive support from any organization for the submitted work. The authors have no competing interests to declare that are relevant to the content of this article.

\end{document}